\documentclass[11pt]{amsart}
\usepackage{color}
\usepackage{amsmath}
\usepackage{amsxtra}
\usepackage{amscd}
\usepackage{amsthm}
\usepackage{amsfonts}
\usepackage{amssymb}
\usepackage{eucal}
\usepackage{epsfig}
\usepackage{graphics}
\usepackage[matrix,arrow]{xy}

\usepackage{url}

\usepackage{hyperref}

\theoremstyle{plain}
\newtheorem{theorem}{Theorem}[section]

\newtheorem{thm}[theorem]{Theorem}

\newtheorem{prop}[theorem]{Proposition}
\newtheorem{lem}[theorem]{Lemma}

\newtheorem{defi}[theorem]{Definition}

\newtheorem{rem}[theorem]{Remark}

\newcommand{\Yim}{\mathcal{Y}^{\C}}

\newcommand{\ZZ}{\mathbb{Z}}

\newcommand{\C}{\mathbb{C}}

\newcommand{\Z}{\mathbb{Z}}

\newcommand{\g}{\mathfrak{g}}

\newcommand{\Psib}{\mbox{\boldmath$\Psi$}}
\newcommand{\Phib}{\mbox{\boldmath$\Phi$}}
\newcommand{\Psibo}{\overline{\mbox{\boldmath$\Psi$}}}

\newcommand{\nc}{\newcommand}
\nc{\on}{\operatorname}
\nc{\la}{\lambda}
\nc{\wh}{\widehat}
\nc{\wt}{\widetilde}
\nc{\sw}{{\mathfrak s}{\mathfrak l}}
\nc{\ghat}{\wh{\g}}
\nc{\hhat}{\wh{\h}}
\nc{\mc}{\mathcal}
\nc{\bi}{\bibitem}
\nc{\pa}{\partial}
\nc{\ppart}{(\!(t)\!)}
\nc{\pparl}{(\!(\la)\!)}
\nc{\zpart}{(\!(z^{-1})\!)}
\nc{\n}{{\mathfrak n}}
\nc{\ol}{\overline}
\nc{\mb}{\mathbf}
\nc{\bb}{{\mathfrak b}}
\nc{\su}{\wh\sw_2}
\nc{\h}{{\mathfrak h}}
\nc{\can}{\on{can}}
\nc{\ntil}{\wt{\n}}
\nc{\pone}{{\mathbb P}^1}
\nc{\bs}{\backslash}
\nc{\al}{\alpha}
\nc{\gt}{{\mathfrak g}'}
\nc{\ds}{\displaystyle}

\nc{\OO}{{\mc O}}

\def\lg{{}^L\hspace*{-0.4mm}\g}

\theoremstyle{definition}

\begin{document}

\title{Screening operators and Lie algebra symmetry of $q$-characters}

\author{Edward Frenkel}

\address{Department of Mathematics, University of California,
  Berkeley, CA 94720, USA}

\author{David Hernandez}

\address{Universit\'e Paris Cit\'e, Sorbonne Universit\'e, CNRS,
  IMJ-PRG, F-75013, Paris, France}

\begin{abstract} We extend the action of the screening
  operators of a simply-laced quantum affine algebra
  $U_q(\widehat{{\mathfrak g}})$ to the Grothendieck ring
  $K_0(\mathcal{O})$ of the category $\mathcal{O}$ of modules over its
  Borel subalgebra $U_q(\widehat{{\mathfrak b}})$
  and prove that they satisfy the Serre relations of the nilpotent Lie
  subalgebra $\mathfrak{n}_-$ of $\mathfrak{g}$. We use these operators
  to define an action of the Borel subalgebra $\mathfrak{b}_-$ of
  $\mathfrak{g}$ on
  $K_0(\mathcal{O})$ and to describe the Grothendieck ring of the
  category of finite-dimensional representations of
  $U_q(\widehat{\mathfrak{g}})$ as invariants of this
  action. We also formulate a conjecture about this
  action in the non-simply laced case.
\end{abstract}

\maketitle

\setcounter{tocdepth}{1}

\tableofcontents

\section{Introduction}

\subsection{}

Screening operators play an important role in representation theory
and mathematical physics. The term was coined by Dotsenko and Fateev
in their pioneering work \cite{DF} on the correlation functions in the
minimal models of two-dimensional conformal field theory. They
computed these correlation functions using conformal blocks of a free
field theory, in which certain operators were inserted with the
purpose of ``screening'' the charges of the free field; hence the name
{\em screening operators}.

From the representation theory perspective, we consider an embedding
of the Virasoro vertex algebra into a Heisenberg vertex algebra, and
find that the image of this embedding is in the kernel of a screening
operator (actually, there are two of them for each value of the
central charge). Later, it was realized \cite{LF,FF:ds,FF:gd} that the
Virasoro algebra is a member of a family of ${\mc W}$-{\em algebras}
${\mc W}_k(\g)$ (where $k \in \C$ is a parameter related to the
central charge), so that ${\mc W}_k(sl_2)$ is the Virasoro
algebra. The ${\mc W}$-algebra ${\mc W}_k(\g)$ was originally defined
in \cite{FF:ds,FF:gd} via the {\em quantum Drinfeld--Sokolov reduction}
of the affine Kac--Moody algebra $\ghat$ of level $k$ (see \cite{FB},
Ch. 15 for a detailed account). As in the case of the Virasoro
algebra, ${\mc W}_k(\g)$ can be embedded into a Heisenberg vertex
algebra, and the image lies in the intersection of kernels of $\ell =
\on{rank}(\g)$ screening operators $S_{i,k}$ labeled by the simple
roots $\alpha_i, i \in I$, of $\g$ \cite{FF:ds,FF:gd,FB}. Moreover, it
was shown in \cite{FF:laws} that ${\mc W}_k(\g)$ can be {\em defined}
as the intersection of kernels of the $S_{i,k}, i \in I$, for generic
$k$, and this definition can then be extended to all $k \in \C$.

The ${\mc W}$-algebra ${\mc W}_k(\g)$ has two classical limits, when
it becomes commutative (with a Poisson structure): $k \to \infty$ and
$k \to -h^\vee$, the so-called {\em critical level}. In the limit $k
\to \infty$, ${\mc W}_\infty(\lg)$ is the classical ${\mc W}$-algebra
defined by Drinfeld and Sokolov \cite{DS}, following Gelfand and Dikii
\cite{GD}. In the critical level limit, on the other hand, ${\mc
  W}_{-h^\vee}(\g)$ has been proved in \cite{FF:gd,F:book} to be
isomorphic to ${\mc W}_\infty(\lg)$, where $\lg$ is the Lie algebra
{\em Langlands dual} to $\g$.\footnote{This isomorphism has been used
in the Beilinson--Drinfeld construction \cite{BD} of the geometric
Langlands correspondence.}

In \cite{FR1}, Frenkel and Reshetikhin defined a deformation ${\mc
  W}_{q,-h^\vee}(\g)$ of ${\mc W}_{-h^\vee}(\g)$ as the center of the
(completed) quantum affine algebra $U_q(\ghat)$ at the critical
level. Unlike the case of $U(\ghat)$, when there are no explicit
formulas for the central elements, one can construct them explicitly
in the case $q \neq 1$. Namely, in \cite{RSTS,DE} the universal
$R$-matrix of $U_q(\ghat)$ was used to assign central elements in
$U_q(\ghat)$ at the critical level to
elements of the Grothendieck ring $\on{Rep} U_q(\ghat)$ of finite-dimensional
representations of $U_q(\ghat)$ of level 0.

Motivated by this connection, Frenkel and Reshetikhin
introduced in \cite{Fre} the $q$-{\em character homomorphism} $\chi_q$
from $\on{Rep} U_q(\ghat)$ to
\begin{equation}   \label{Yim}
{\mc Y} := \Z[Y_{i,a}^{\pm 1}]_{i\in I, a\in\mathbb{C}^\times}.
\end{equation}
From the point of view of the above discussion, this
homomorphism is the $q$-analogue of the embedding of ${\mc
  W}_{-h^\vee}(\g)$ into a Heisenberg-Poisson algebra appearing in
the limit $k \to -h^\vee$ of the embedding of ${\mc W}_k(\g)$ into a
Heisenberg algebra discussed above. Therefore, it is natural to
expect that the image of this embedding is equal to the intersection
of kernels of some $q$-deformations of the screening operators
$S_{i,-h^\vee}, i \in I$ (the
limits of the screening operators $S_{i,k}, i \in I$, as $k \to
-h^\vee$).

These $q$-deformed screening operators were defined in
\cite{FR:w}.\footnote{In fact, ${\mc W}_k(\ghat)$ and ${\mc
  W}_{q,-h^\vee}(\g)$ are particular limits of a two-parameter family
of {\em deformed ${\mc W}$-algebras} ${\mc W}_{q,t}(\g), q,t \in \C
\neq 0$, introduced in \cite{FR:w} (following earlier work
\cite{SKAO,FF:w,AKOS} in the case of $\g=sl_n$). The screening
operators we are discussing here are the corresponding limits of
the screening operators of ${\mc W}_{q,t}(\g)$ defined in
\cite{FR:w}.} Let us denote them by $S_i, i \in I$. It was conjectured
in \cite{FR:w} and proved in \cite{FM} that the image of the
$q$-character homomorphism $\chi_q$ is equal to the intersection of
their kernels. Thus, $\chi_q$ identifies
$\on{Rep} U_q(\ghat)$ with this intersection:
\begin{equation}    \label{isom}
  \chi_q: \; \; \on{Rep} U_q(\ghat) \; \overset{\sim}\longrightarrow
  \; \bigcap_{i \in I} \on{Ker} S_i \; \subset \; {\mc Y}.
\end{equation}

\subsection{} The isomorphism \eqref{isom} gives us a powerful tool
for studying the Grothendieck ring $\on{Rep} U_q(\ghat)$; for example,
it was used in \cite{FM} to give an algorithm for finding the
$q$-characters of the fundamental representations of
$U_q(\ghat)$. This begs the question:

\medskip

{\em What is the meaning of the screening operators $S_i, i \in I$,
  from the perspective of finite-dimensional representations of
  $U_q(\ghat)$ and their $q$-characters?}

\medskip

The first attempt to answer this question was made in our
paper \cite{FH3}, where we defined an action of the Weyl group $W$ of
$\g$ on a certain completion of the ring ${\mc Y}$, the codomain of
the $q$-character homomorphism $\chi_q$, and identified
the screening operators $S_i, i \in I$, with the subleading terms of
simple reflections from $W$ in a certain limit.

In this paper, we offer a better explanation in the case of a
simply-laced simple Lie algebra $\g$. We use the category ${\mc O}$ is
the category of representations (possibly, infinite-dimensional) of
the subalgebra $U_q(\wh{\mathfrak{b}}) \subset U_q(\ghat)$, where
$\wh{\mathfrak{b}}$ is a Borel subalgebra of $\ghat$, introduced by
the second author and Jimbo in \cite{HJ}. It includes the category of
finite-dimensional representations of $U_q(\ghat)$ as a full
subcategory, and hence $\on{Rep} U_q(\ghat)$ is a subring of $K_0({\mc
  O})$. We prove the following:

\medskip

{\em There is an action of the Borel subalgebra $\mathfrak{b}_-$ of a
  simply-laced simple Lie algebra $\g$ on the complexified
  Grothendieck ring $K^{\C}_0({\mc O})$ of the corresponding category
  ${\mc O}$, such that
  the action of the generators $f_i, i \in I$, of the nilpotent Lie
  subalgebra ${\mathfrak n}_- \subset \mathfrak{b}_- \subset \g$ is
  given by the screening operators $S_i, i \in I$, extended from
  ${\mc Y}$ to $K^{\C}_0(\OO)$.}

\medskip

More precisely, we will define the action of
  $\mathfrak{b}_-$ on the complexified Grothendieck ring of a large
  subcategory of the category ${\mc O}$, generated by the classes of
  modules with spectral parameters in the set $aq^{\mathbb Z}$ for
  some $a \in \C^\times$. It is straightforward to extend this action
  to the entire $K^{\C}_0({\mc O})$.

\begin{rem} This implies that the screening operators
  $S_i, i \in I$, acting on $K^{\C}_0(\OO)$, satisfy the Serre
  relations of ${\mathfrak n}_-$. In retrospect, this is not so
  surprising as their $q \to 1$ limits $S_{i,-h^\vee}, i \in I$, have
  been known to satisfy these relations for a long time ago, see
  \cite{FF:laws}.\qed
\end{rem}

More precisely, for any simply-laced simple Lie algebra $\g$, we do
the following:

\begin{itemize}

  \item[(i)] Construct
    an action of the Borel subalgebra $\mathfrak{b}_-$ of $\g$ on
    $K^{\C}_0({\mc O})$.

  \item[(ii)] Identify the operators corresponding to the action of
    the generators $f_i, i \in I$, of the nilpotent Lie subalgebra
    ${\mathfrak n}_- \subset \g$ with the screening operators
    $S_i$.

\end{itemize}

Let us decompose $\bb_- = \h \oplus \n_-$, where $\h$ is a Cartan
subalgebra of $\g$. We prove that $\h$ acts by zero on the
complexification $\Yim$ of ${\mc Y}$, so the space of
$\bb_-$-invariants in $\Yim$ is the same as the space of
$\n_-$-invariants in $\Yim$, which is the intersection of kernels of
the operators $f_i = S_i, i \in I$. But we know from \cite{FM} that
the intersection of kernels of the screening operators $S_i, i \in I$,
acting on ${\mc Y}$ (see formula \eqref{isom}) is isomorphic to
$\on{Rep} U_q(\ghat)$. Therefore the complexification of $\on{Rep}
U_q(\ghat)$ is isomorphic to the subalgebra of $\bb_-$-invariants in
$\Yim$.

\begin{rem} The key realization that led us to these results is the
  observation that the elements $S_{i,x}, i \in I, x \in \C^\times$,
  which appear in the construction of the screening operators in
  \cite{Fre} (see formulas \eqref{wtYi} and \eqref{relation} below)
  satisfy almost the same relations as certain
  $\ell$-weights in $K_0({\mc O})$, which we call the {\em presimple
    $\ell$-roots}, up to a power of $q$.\qed
\end{rem}

Our results give a satisfactory resolution of the long-standing
question of the true meaning of the screening operators $S_i, \in I$,
from the perspective of the quantum affine algebras. 

We expect that our $\bb_-$-action can be extended to a $\g$-action on
a natural subalgebra of $K^{\C}_0({\mc O})$, and in this paper, we do
this explicitly in the $\mathfrak{sl}_2$-case.  We expect that the
subalgebra of invariants of this $\g$-action is equal to the image of
the complexified $q$-character homomorphism; that is, the
complexification of $\on{Rep} U_q(\ghat)$ is isomorphic to the
subalgebra of $\g$-invariants in $K^{\C}_0({\mc O})$.

\begin{rem}
The existence of $\g$-action on $K^{\C}_0({\mc O})$ is closely related
to the fact that certain elements of $K^{\C}_0({\mc O})$, which are
the classes of modules $L(\Psib_{w(\omega_i),a}), i \in I, w \in W, a \in
\C^\times$, in the category $\OO$ introduced in \cite{FH4}, are
solutions of some special $q$-difference equations.

For example, for $\g=sl_2$, this equation is the Baxter $TQ$-relation:
\begin{equation}    \label{second}
({\mb D}^2 - T_{aq}{\mb D} + 1) Q_a = 0,
\end{equation}
where ${\mb D} \cdot f_a = f_{aq^2}$; $T_a = [L(Y_{1,a})]$, the class
of the two-dimensional irreducible module in the category $\OO$ which
is the restriction of the fundamental representation of
$U_q(\wh\sw_2)$ to $U_q(\wh\bb)$; and $Q_a = [L(\Psib_{\omega_1,a})]$,
the class of an irreducible module in the category $\OO$ called the
{\em prefundamental representation}.

As explained in \cite{FH,FH4}, this equation can be obtained from the
$q$-character of $L(Y_{1,a})$:
$$
\chi_q(L(Y_{1,a})) = Y_{1,a} + Y_{1,aq^2}^{-1}
$$
by replacing the variable $Y_{1,a}$ with the ratio
$\dfrac{Q_{aq^{-1}}}{Q_{aq}}$ (up to a factor which is a
power of $q$).

Now, since the above $q$-difference equation has order two, it has a
two-dimensional space of solutions. We already know one of them:
$[L(\Psib_{\omega_1,a})]$. It turns out (see \cite{FH4}) that a
linearly independent solution can be obtained by taking the class of
another irreducible module in the category $\OO$; namely,
$L(\Psib_{s_1(\omega_1),a})$ (here $s_1$ is the non-trivial element of
the Weyl group of $sl_2$). There is a natural action of $sl_2$ on this
two-dimensional space of solutions, such that the action of $f \in
sl_2$ is the screening operator $S_1$.

Likewise, for any other simple Lie algebra $\g$ and each $w \in W$, the
classes of the modules $L(\Psib_{w(\omega_i),a}), i \in I, a \in \C^\times$,
introduced in \cite{FH4} (which are conjecturally simple) are also
solutions of certain $q$-difference equations (on an $I$-tuple of
functions), which we called the {\em generalized Baxter
  $TQ$-relations} in \cite{FH}. These equations are obtained from the
$q$-characters of finite-dimensional irreducible representations $V$
of $U_q(\ghat)$ in the same way as the above second-order equation was
obtained from the $q$-character of the two-dimensional representation
$L(Y_{1,a})$ of $U_q(\wh{sl}_2)$ (see \cite{FH,FH4} for
details).

If $V$ is minuscule (such as $L(Y_{1,a})$), then for varying $w
\in W$, the classes $[L(\Psib_{w(\omega_i),a})]$, $i \in I$, give us a
basis of solutions of the corresponding $q$-difference equation. In
other words, we obtain a basis of solutions of this equation by using
a Weyl group action on $K_0^{\C}(\OO)$ constructed in \cite{FH3} (under
this action, an element $w \in W$ maps $[L(\Psib_{\omega_i,a})]$ to
$[L(\Psib_{w(\omega_i),a})]$).

For a general $V$, however, this Weyl group action is not sufficient
to obtain a basis of solutions. Instead, we should utilize an action
of the Lie algebra $\g$ on the space of solutions. And the point is
that the corresponding action of the Borel subalgebra $\bb_-$ of $\g$
on $K_0^{\C}(\OO)$ is precisely the action we are considering in this
paper. In particular, the screening operators generate solutions from
the ``highest weight'' solution corresponding to the classes of the
prefundamental representations $L(\Psib_{\omega_i,a}), i \in I$.

This is closely connected to the fact that for simply-laced $\g$ these
$q$-difference equations can be interpreted in terms of the
$(G,q)$-opers, see \cite{FKSZ,KZ}. Note also that in the $q \to 1$
limit, these $q$-difference equations become differential equations
described by the ordinary $G$-opers, and one can similarly generate
solutions of these differential equations using the $q=1$ versions of
the screening operators.\qed
\end{rem}

Analogous screening operators can also be defined for non-simply laced
Lie algebras. Our conjecture is that they give rise to an action of a
Borel subalgebra of Langlands dual Lie algebra $^L\g$ on
$K^{\C}_0(\OO)$, and this action can be extended to an action of
$^L\g$ itself.  Moreover, we conjecture that this action of
$^L\mathfrak{g}$ can be further extended to an action of the
simply-laced Lie algebra $(^L \mathfrak{g})'$ from which $^L\g$ is
obtained as the Lie subalgebra of invariants under an automorphism of
order $2$ or $3$. The construction of this action involves a new kind
of screening operators which we will define in a follow-up paper
\cite{FH:new}.

The results of this paper were obtained in the summer of 2023. Since
then, by an entirely different method, an action of the nilpotent Lie
subalgebra of $\g$ has been constructed in \cite{FL} and in
\cite{KLLLPW} for simply-laced $\g$, using the results of \cite{VV}
(in fact, they constructed the action of the whole Lie algebra
$\g$). Their construction of this action is less direct (and the
connection to the screening operators was not made)
but we expect that these actions are the same.

The paper is organized as follows. In Section \ref{def1},
  we give the background and recall several constructions that we use
  in this paper, including the screening operators introduced in
  \cite{Fre}. In Section \ref{topring}, we define the topological ring
  and in Section \ref{op} we extend the
  screening operators to this ring. In Section \ref{sersec}, we
  establish the Serre relations between these operators and we obtain
  an action of the Borel subalgebra $\bb_-$ of $\g$. The action of
  $\bb_-$ is extended to $\g$ in the case $\g=sl_2$ in Section
  \ref{adddisc}.

\medskip

\noindent {\bf Acknowledgments.} We thank Dmytro Volin for email
correspondence and for sharing the video of his talk \cite{Volin}, in
which some related constructions are discussed.

  The authors state that AI models have not been used at any stage of
  their work on this paper.

\section{Definitions}\label{def1}

In this section we recall the main concepts we use this
paper.  {\em Unless it is stated otherwise, we will assume
throughout that $\g$ is a simple Lie algebra over $\C$.}

We denote by $C = (C_{i,j})_{i,j\in I}$ its Cartan matrix where 
$I=\{1,\ldots, n\}$. Let
$\{\alpha_i\}_{i\in I}$, $\{\alpha_i^\vee\}_{i\in I}$,
$\{\omega_i\}_{i\in I}$, $\{\omega_i^\vee\}_{i\in I}$, and
${\mathfrak{h}}$ be the simple roots, the simple coroots, the
fundamental weights, the fundamental coweights, and a fixed Cartan
subalgebra of $\g$, respectively.  We set $Q=\oplus_{i\in
  I}\Z\alpha_i$, $Q^+=\oplus_{i\in I}\Z_{\ge0}\alpha_i$,
$P=\oplus_{i\in I}\Z\omega_i$.   Let
$D=\mathrm{diag}(d_1,\ldots,d_n)$ be the unique diagonal matrix such
that $B=DC$ is symmetric and $d_i$'s are relatively prime positive
integers.  Let $W$ be the Weyl group of
$\mathfrak{g}$, generated by simple reflections $s_i$ ($i\in I$).
We fix a non-zero complex number $q$ which is
not a root of unity. We set $q_i=q^{d_i}$.

The Grothendieck ring $K_0(\OO)$, as defined in
\cite{FH4},\footnote{Note that $K_0(\OO)$ is actually a {\em
  completion} of the ordinary Grothendieck ring of the category $\OO$,
a point that will be made more precise below.} is generated by
the {\em prefundamental $\ell$-weights} and their inverses,
$\Psib_{i,a}^{\pm 1}, i \in I, a \in \C^\times$ (however, $K_0(\OO)$
is {\em not} freely generated by these $\ell$-weights, as we see
below). On the other hand, the ring ${\mc Y}$ (see formula \eqref{Yim})
is freely generated by the {\em fundamental $\ell$-weights} and their
inverses, $Y^{\pm 1}_{i,a}, i \in I, a \in \C^\times$. Under the embedding
${\mc Y} \hookrightarrow K_0(\OO)$, we have
\begin{equation}    \label{Yia}
Y_{i,a} \mapsto u_i \Psib_{i,aq_i^{-1}}\Psib_{i,aq_i}^{-1}.
\end{equation}
where $u_i$ is the class of the one-dimensional representation of the
Borel subalgebra $U_q(\wh{\mathfrak{b}}) \subset U_q(\ghat)$ (whose
representations are objects of the category $\OO$) corresponding to
the $i$th fundamental weight.

Now let us define {\em presimple $\ell$-roots} $\Phib_{i,a}, i \in I$,
as the unique monomials in $\Psib_{i,a}^{\pm 1}$ such that under the
embedding ${\mc Y} \hookrightarrow K_0(\OO)$, we have
\begin{equation}    \label{Aia}
A_{i,a} \mapsto v_i \Phib_{i,aq_i^{-1}}\Phib_{i,aq_i}^{-1},
\end{equation}
where $v_i$ is the class of the one-dimensional representation of the
Borel subalgebra $U_q(\wh{\mathfrak{b}})$ corresponding to the $i$th
simple root and $A_{i,a}$ is
$$Y_{i,aq_i}
  Y_{i,aq_i^{-1}} \cdot \prod_{j|C_{j,i} =
    -1}Y_{j,a}^{-1} \cdot \prod_{j|C_{j,i} =
    -2}Y_{j,aq^{-1}}^{-1}Y_{j,aq}^{-1} \cdot \prod_{j|C_{j,i} = -3}
  Y_{j,aq^{-2}}^{-1}Y_{j,a}^{-1}Y_{j,aq^2}^{-1}.
$$

The above relations on the $\Phib_{i,a}$ are almost the same relations
that appear in the definition of the screening operators in
\cite{Fre}. The screening operators $S_i, i \in I$, were defined in
\cite{Fre} as follows: Consider the free ${\mc Y}$--module
\begin{equation}    \label{wtYi}
\wt{{\mc Y}}_i := \bigoplus_{x \in \C^\times} {\mc Y} \otimes S_{i,x}, \qquad
i \in I.
\end{equation}
Let ${\mc Y}_i$ be the quotient of $\wt{\mc Y}_i$ by the submodule generated
by elements of the form
\begin{equation}\label{relation}
S_{i,xq_i^2} = A_{i,xq_i} S_{i,x}, \qquad x \in \C^\times.
\end{equation}
Thus,
$$
{\mc Y}_i \simeq \bigoplus_{x \in (\C^\times/q^{2\Z})} {\mc Y} \otimes S_{i,x},
$$
and so ${\mc Y}_i$ is also a free ${\mc Y}$--module.

Next, define a linear operator $\wt{S}_i: {\mc Y} \to \wt{\mc Y}_i$ by the
formula
$$
\wt{S}_i \cdot Y_{j,a} = \delta_{i,j} Y_{i,a} S_{i,a},
$$
and the Leibniz rule: $\wt{S}_i \cdot (ab) = (\wt{S}_i \cdot a) b + a
(\wt{S}_i \cdot b)$.

Finally, the {\em screening operator} ${\bf S}_i: {\mc Y}
  \to {\mc Y}_i$ is defined in \cite{Fre} as the composition of
  $\wt{S}_i$ and the projection $\wt{\mc Y}_i \to {\mc Y}_i$.

\section{Topological ring}\label{topring}

We define the topological ring on which our extended screening
operators will act. We use freely the notation of \cite{FH3}.

\subsection{Tori}

Consider the ring $\mathcal{Y}' = \mathbb{Z}[\Psib_{i,a}^{\pm 1}, [\omega]]_{1\leq i\leq n, a\in\mathbb{C}^*, \omega \in P_{\mathbb{Q}}}$, 
subject to the relations $[\omega + \omega'] = [\omega][\omega']$ and $[0] = 1$. It contains the subring $\mathcal{Y}$ generated by the 
$$Y_{i,a} = [\varpi_i]\Psib_{aq_i^{-1}}\Psib_{i,aq_i}^{-1}, \quad
\text{ $1\leq i\leq n$, $a\in\mathbb{C}^*$,}$$
and their inverses. We also denote as above $u_i= [\varpi_i]$.

Note that each monomial $\Psib$ in $\mathcal{Y}'$ has a weight $\varpi(\Psib)$, so that we have 
$$\varpi(\Psib_{i,a}^{\pm 1}) = 0 \text{ and }\varpi([\omega]) = \omega.$$

Now, we consider the integral normalized subring 
$$\overline{\mathcal{Y}}_{\mathbb{Z}}' = \mathbb{Z}[\Psibo_{i,a}^{\pm 1}]_{i\in I,a\in q^{\mathbb{Z}}}\subset\mathcal{Y}'$$
where for  $r\in \mathbb{Z}$ and $i\in I$ we use the renormalized variable as in \cite{ghl}: 
$$\Psibo_{i,q^r} = [-(r + 1)\omega_i/(2r_i)]\Psib_{i,q^r}\in\mathcal{Y}'.$$ 
Note that $\overline{\mathcal{Y}}_{\mathbb{Z}}'$ contains the ring generated by the ($i\in I$, $a\in q^{\mathbb{Z}}$)
\begin{equation*}\label{Ypsi}Y_{i,a} = \Psibo_{i,aq_i^{-1}}\Psibo_{i,aq_i}^{-1}\end{equation*}
and their inverses. 

$\overline{\mathcal{Y}}_{\mathbb{Z}}'$  contains also for $a\in
q^{\mathbb{Z}}$ and $i\in I$ the element
$$S_{i,a} = - \Psibo_{i,aq_i}^{-1}
  \Psibo_{i,aq_i^{-1}}^{-1} \cdot \prod_{j|C_{i,j} =
    -1}\Psibo_{j,a} \cdot \prod_{j|C_{i,j} =
    -2}\Psibo_{j,aq^{-1}}\Psibo_{j,aq} \cdot \prod_{j|C_{i,j} = -3}
  \Psibo_{j,aq^{-2}}\Psibo_{j,a}\Psibo_{j,aq^2},
$$
which is the presimple $\ell$-root $\Phib_{i,a}$ up to a weight multiple.

More precisely, if $a = q^r$ then 
$$\varpi(S_{i,a}) = (r + 1) \alpha_i/2r_i.$$ 
This is closely related to the element $\Lambda_{i,a}$ in \cite{Hsh} and following the computation (9.20) one obtains for $i\in I$ and $a\in q^{\mathbb{Z}}$ 
\begin{equation}\label{crucrel}S_{i,aq_i} = A_{i,a} S_{i,aq_i^{-1}},\end{equation}
which is exactly the relation (\ref{relation}), hence the notation.

\begin{prop} Let $i\in I$. The sub $\mathcal{Y}_{\mathbb{Z}}$-module $\mathcal{Y}_{i, \mathbb{Z}}$ of $\overline{\mathcal{Y}}_{\mathbb{Z}}'$ generated by the $S_{i,a}$ ($a\in q^{\mathbb{Z}}$) is free and of finite rank $2 r_i$.
\end{prop}

\begin{proof} By the relation (\ref{crucrel}), the parameters $b$ of factors $\Psib_{i,b}$ of a monomial $Y_{i,.}$ are in the same
orbit in $\mathbb{C}^*/q_i^2$. Hence the $\mathcal{Y}_{\mathbb{Z}}$-module $\mathcal{Y}_{i, \mathbb{Z}}$ is generated by 
$S_{i,1}, S_{i,q}$ if $r_i = 1$, $S_{i,1}, S_{i,q}, S_{i,q^2}, S_{i,q^3}$ if $r_i = 2$, $S_{i,1}, S_{i,q}, S_{i,q^2}, S_{i,q^3}, S_{i,q^4}, S_{i,q^5}$ if $r_i = 3$. Then we see from equation (\ref{Ypsi}) that these elements are linearly independent over $\mathcal{Y}_{\mathbb{Z}}$.
\end{proof}

\begin{rem} By this last Proposition, $\mathcal{Y}_{i, \mathbb{Z}}$
  identifies with the module in \cite{Fre}.
\end{rem}

\subsection{Completion}

We define a completion
$$\overline{\mathcal{Y}}_{\mathbb{Z}}'\subset \widetilde{\mathcal{Y}}_{\mathbb{Z}}'$$
constructed from formal power series in Laurent monomials in $\mathcal{Y}_{\mathbb{Z}}'$ as in \cite[Section 2.3]{FH3}.

More precisely, we define the free $\Z$-module $\widetilde{\mathcal{Y}}_{\mathbb{Z}}'$ consisting of the formal series
\begin{equation}\label{ser}\sum_{m\in S} a_m \cdot m, \qquad a_m \in \Z,\end{equation}
where $S$ is any subset of the set of monomials in $\overline{\mathcal{Y}}_{\mathbb{Z}}'$
such that for any $m \in S$ we have
\begin{equation}    \label{omm}
 \varpi(m) \; \in \; \bigcup_{j = 1,\ldots,N} \{ \lambda_j -
\sum_{i \in I} n_i \al_i \, | \, n_i \geq 0 \}
\end{equation}
for some weights $\la_j, j=1,\ldots,N$, and for any weight $\omega$, we have
\begin{equation}
|\{m\in S|\varpi(m) = \omega\text{ and } a_m\neq 0\}|
< \infty.
\end{equation}

Then $\widetilde{\mathcal{Y}}_{\mathbb{Z}}'$ is a complete topological
ring with respect to the natural topology induced by the standard partial
ordering on the sets of weights, and it is a
completion of the ring $\overline{\mathcal{Y}}_{\mathbb{Z}}'$ with respect to this topology.

$\widetilde{\mathcal{Y}}_{\mathbb{Z}}'$ contains  
$$\overline{\mathcal{Y}}_{\mathbb{Z}}' \; \underset{\mathbb{Z}[A_{i,a}^{\pm 1}]_{i\in I,
  a\in q^{\mathbb{Z}}}}\bigotimes \ZZ((A_{i,a}^{- 1}))_{i\in I,
  a\in q^{\mathbb{Z}}}.$$
For example, for $i\in I$ and $a\in q^{\mathbb{Z}}$, we have 
$$\Sigma_{i,a} = S_{i,aq_i}^{-1} \sum_{m\geq 0}   S_{i,aq_i^{1 - 2m}}\in \widetilde{\mathcal{Y}}_{\mathbb{Z}}'.$$
This coincides with the element obtained \cite{FH3} as solution of the $q$-difference equation
\begin{equation}\label{qdiff}\Sigma_{i,a}  = 1 + A_{i,a}^{-1}\Sigma_{i,aq_i^{-2}}.\end{equation}

\subsection{Automorphisms}

For $a\in q^{\mathbb{Z}}$, we have an automorphism $\overline{\tau}_a$ of $\overline{\mathcal{Y}}_{\mathbb{Z}}'$ defined by $\overline{\tau}_a(\Psibo_{i,b}) = \Psibo_{i,ab}$ for any $i\in I$, $b\in\mathbb{C}^*$. 
Note that $\overline{\tau}_a$ does not commute with $\varpi$, and so it does not preserve weights. 
For $a,b\in q^{\mathbb{Z}}$ and $i\in I$, we have however $\overline{\tau}_a(Y_{i,b}) = Y_{i,ab}$.

\begin{rem}
Note that $\overline{\tau}_a$ does not extend by continuity to $\widetilde{\mathcal{Y}}_{\mathbb{Z}}'$. For instance in the 
$sl_2$-case, we have the sequence
$\Psibo_{q^{-2}}^{-4k}$ of weight $-k\alpha_1$ which converges to $0$ 
but its image by $\tau_{q^2}$ is $\Psibo_{1}^{-4k}$ of weight $k\alpha_1$ which does not. Hence for $\chi\in \widetilde{\mathcal{Y}}_{\mathbb{Z}}'$, $\tau_a(\chi)$ is a formal power series which might be or not well-defined in $\widetilde{\mathcal{Y}}_{\mathbb{Z}}'$.
\end{rem}

However, we have the following.

We consider intermediate completions
  $\widetilde{\mathcal{Y}}_{\leq R}$ in
  $\widetilde{\mathcal{Y}}_{\mathbb{Z}}'$ such that
$$\overline{\mathcal{Y}}_{\leq R}'\subset
\widetilde{\mathcal{Y}}_{\leq R}\subset
\widetilde{\mathcal{Y}}_{\mathbb{Z}}'.$$  Each of them
  consists of the series (\ref{ser}) in which the monomials are in
  $\overline{\mathcal{Y}}_{\leq R}' = \mathbb{Z}[\Psibo_{i,q^r}^{\pm
      1}]_{i\in I, r\leq R}$. We will also consider
$$\widetilde{\mathcal{Y}}_{\leq }' = \bigcup_{R\in \mathbb{Z}}\widetilde{\mathcal{Y}}_{\leq R}'.$$

\begin{lem}\label{cst} Let $\chi\in \widetilde{\mathcal{Y}}_{\leq }'$ and $a\in q^{\mathbb{Z}}\setminus\{1\}$ such that $\tau_a(\chi)$ is well-defined in $\widetilde{\mathcal{Y}}_{\leq }'$ and $\tau_a(\chi) = \chi$. Then $\chi\in \mathbb{Z}$ is a constant.
\end{lem}

\begin{proof} First we suppose that $a = q^{r}$ with $r > 0$. Suppose that $\chi$ is not constant. As $\chi \in  \widetilde{\mathcal{Y}}_{\leq }'$, there  and let $R\in \mathbb{Z}$ maximal so that a $\Psibo_{j,q^R}$ occurs in $\chi$. But then $\Psibo_{j,q^{R + r}}$ occurs in  $\tau_a(\chi) = \chi$, contradiction. If $r < 0$, we do the same reasoning with $\tau_a(\chi)$ instead of $\chi$ and $a^{-1}$ instead of $a$.
\end{proof}

\section{Extended screening operators}\label{op}

In this section, we  extend the action of the screening
  operators ${\mathbf S}_i$ to the completions
  $\tilde{\mathcal{Y}}_{\leq}'$ and
  $\wt{\mathcal{Y}}_{\mathbb{Z}}'$ of
  $\mathcal{Y}_{\mathbb{Z}}$, and we also define the action of the
  Cartan subalgebra ${\mathfrak h}$ of ${\mathfrak b}$.

  \subsection{Derivation $S_i$}

We extend the screening operators from
  $\mathcal{Y}_{\mathbb{Z}}$ to $\overline{\mathcal{Y}}_{\mathbb{Z}}'$.

\begin{defi} Let $i\in I$. We define the derivation 
$$S_i : \overline{\mathcal{Y}}_{\mathbb{Z}}'\rightarrow
  \widetilde{\mathcal{Y}}_{\mathbb{Z}}',$$
  by the formula
$$S_i(\Psibo_{j,a}) = - \delta_{i,j} \Psibo_{i,a} S_{i,aq_i^{-1}}
  \Sigma_{i,aq_i^{-2}} = - \delta_{i,j} \Psibo_{i,a} \sum_{m\geq 0}
  S_{i,aq_i^{-1 - 2m}}$$
  for all $j\in I$ and $a = q^r$.
\end{defi}

This formula implies that
$$
S_i(\Psibo_{j,a}^{-1}) = - \delta_{i,j}
\Psibo_{i,a}^{-1} S_{i,aq_i^{-1}} \Sigma_{i,aq_i^{-2}}.
$$

\begin{lem}\label{idet} The restriction of $S_i$ to $\mathcal{Y}_{\mathbb{Z}}$ is
  equal to the screening operator  ${\mathbf S}_i$ of
  \cite{Fre} (the definition is recalled in Section \ref{def1} of the
  present paper)
$${\mathbf S}_i :  \mathcal{Y}_{\mathbb{Z}}\rightarrow \mathcal{Y}_{i,\mathbb{Z}}.$$
Equivalently, for any $i,j\in I$ and $a\in q^{\mathbb{Z}}$, we have
$$S_i(Y_{j,a}^{\pm 1}) = \pm \delta_{i,j} Y_{i,a}^{\pm 1} S_{i,a}.$$
\end{lem}

\begin{proof} For $j\neq i$, we have clearly $S_i(Y_{j,a}) = 0$. For $i = j$, we obtain that 
$$S_i(Y_{i,a}) = - \Psibo_{i,aq_i^{-1}}\Psibo_{i,aq_i}^{-1}  S_{i,aq_i^{-2}} \Sigma_{i,aq_i^{-3}} 
+  \Psibo_{i,aq_i^{-1}} \Psibo_{i,aq_i}^{-1}  S_{i,a} \Sigma_{i,aq_i^{-1}}$$
$$= Y_{i,a} S_{i,a} (\Sigma_{i,aq_i^{-1}} - A_{i,aq_i^{-1}}^{-1} \Sigma_{i,aq_i^{-3}}) = Y_{i,a} S_{i,a}.$$
\end{proof}

\begin{rem}\label{ssi} (i) The spectral parameters (that is, the complex numbers $b$ of the variables $\Psi_{k,b}^{\pm 1}$) that appear in $S_i(\Psibo_{j,q^r})$ are of the form $q^s$ with $s\leq r + \epsilon$ where $\epsilon = 0$, except for type $G_2$ where $\epsilon = 1$.

(ii) The highest weight occurring as the weights of the monomials in $S_i(\Psibo_{i,q^r}^{\pm 1})$ is 
$$\varpi(\Psibo_{i,q^r}^{\pm 1})  + \frac{(r + 1 - r_i)}{2s_i} \alpha_i.$$
Hence for a monomial $\Psib$, the weight of monomials in $S_i(\Psib)$ are lower than 
$$\varpi(\Psib)  + \frac{R + 1 - r_i}{r_i} \alpha_i$$
where $R$ is the largest number, such that $q^R$ occurs at a spectral
parameter in $\Psib$.
\end{rem}

We want to extend $S_i$, but the completion $\widetilde{\mathcal{Y}}_{\mathbb{Z}}'$ is too large for this purpose. 

\begin{prop}\label{pfex} The restriction of $S_i$  to $\overline{\mathcal{Y}}_{\leq R}'$ extends uniquely to a continuous derivation 
$$\widetilde{\mathcal{Y}}_{\leq R}\rightarrow \widetilde{\mathcal{Y}}_{\leq R + \epsilon}.$$
\end{prop}

\begin{proof} 
We first need to show that for any formal series (\ref{ser}) $\chi\in \widetilde{\mathcal{Y}}_{\leq R}'$, the series obtained by replacing each monomial
$\Psib$ in $\chi$ by $S_i(\Psib)$ is well-defined in $\widetilde{\mathcal{Y}}_{\leq R + \epsilon}'$.
By (i) in Remark \ref{ssi}, each $S_i(\Psib)$ is a finite sum of series well-defined in $\widetilde{\mathcal{Y}}_{\leq R + \epsilon}'$. 

Now, we use (ii) in Remark \ref{ssi}. Namely, consider the weight
$\Lambda = (R + 1 - r_i) \alpha_i/2r_i$. Then
the weights of the monomial in $S_i(\Psib)$ are all lower than $\varpi(\Psib)  + \Lambda$. This implies that for each weight, only a finite number 
of $\Psib$ can contribute to the monomials in $S_i(\chi)$ of weight of $\Psib$. Moreover, there is a finite set of weights $S$ so that the weights
of the monomials in $S(\chi)$ are lower than these monomials. Then, we obtain a well-defined series in $\widetilde{\mathcal{Y}}_{\leq R + \epsilon}'$. 

The continuity is then guaranteed by the fact that the bounds of the
weights of $\chi$ are the bounds of the weights of $[-\Lambda]S_i(\chi)$.
\end{proof}

Taking the union over $R$, we obtain a derivation 
$$S_i : \widetilde{\mathcal{Y}}_{\leq }'\rightarrow \widetilde{\mathcal{Y}}_{\leq }'.$$

\begin{rem} Although this derivation is continuous on each $\widetilde{\mathcal{Y}}_{\leq R}'$, it is not continuous on the whole ring $\widetilde{\mathcal{Y}}_{\leq }'$. 
For instance, in the $sl_2$-case, $\Psibo_{1, q^{2r+1}}$ whose weight is $-(r+1)\omega_1$ converges to $0$ 
as $r\rightarrow +\infty$, but 
not its image $S_1(\Psibo_{1, q^{2r+1}})$ whose highest weight is $r\omega_1$.
\end{rem}

\begin{lem}\label{equi} Let $\chi\in \widetilde{\mathcal{Y}}_{\leq }'$ and $a\in q^{\mathbb{Z}}$ such that $\tau_a(\chi)$ is well-defined in $\widetilde{\mathcal{Y}}_{\leq }'$. Then for $i\in I$ we have that $\tau_a(S_i(\chi))$ is well-defined in $\widetilde{\mathcal{Y}}_{\leq }'$  and
$$\tau_a(S_i(\chi)) = S_i(\tau_a(\chi)).$$
\end{lem}

\begin{proof} By construction, this is true for $\chi$ of the form $\Psib_{j,b}$, and so this is true for 
$\chi\in \mathcal{Y}_{\mathbb{Z}}'$. Now consider $\chi$ and $a\in q^{\mathbb{Z}}$ as in the statement. Then 
$\chi$ is an (infinite) sum of monomials $\sum a_{\Psib} \Psib$ and $\tau_a(\chi) = \sum a_{\Psib} \tau_a(\Psib)$ is well-defined in $\widetilde{\mathcal{Y}}_{\leq }'$ by the hypothesis. Now, by definition, $S_i(\tau_a(\chi)) = \sum a_{\Psib} S_i(\tau_a(\Psib))$ is a well-defined formal sum in $\widetilde{\mathcal{Y}}_{\leq }'$. Hence 
$\sum a_{\Psib} \tau_a(S_i(\Psib))$ is well-defined in $\widetilde{\mathcal{Y}}_{\leq }'$.
But $S_i(\chi) = \sum a_{\Psib} S_i(\Psib)$ is well-defined in $\widetilde{\mathcal{Y}}_{\leq }'$, and we obtain 
that $\tau_a(S_i(\chi)) = \sum a_{\Psib} \tau_a(S_i(\Psib))$ is consequently well-defined in $\widetilde{\mathcal{Y}}_{\leq }'$.
\end{proof}

\subsection{Derivation $H_i$}

We obtain the following as in Proposition \ref{pfex} above.

\begin{prop} For $R\in\mathbb{Z}$, there is a unique continuous derivation $H_i$ of $\widetilde{\mathcal{Y}}_{\leq R}'$ so that for $j\in I$ and $a = q^r$ with $r\leq R$, we have
$$H_i(\Psibo_{j,a}) = \delta_{i,j} \Psibo_{j,a}.$$
It induces a derivation 
$$H_i : \widetilde{\mathcal{Y}}_{\leq }'\rightarrow \widetilde{\mathcal{Y}}_{\leq }'.$$
\end{prop}

Note that it follows from the definition that $H_i$ is zero on 
$$\mathcal{Y}_\mathbb{Z}\subset \widetilde{\mathcal{Y}}_{\leq }'.$$

\subsection{First relations}

\begin{prop}\label{hs} For any $i,j\in I$, we have
$$[H_i,S_j] = - C_{j,i} S_j.$$
\end{prop}

\begin{proof} It suffices to prove the equality on each $\widetilde{\mathcal{Y}}_{\leq R}'$.
As $[H_i,S_j]$ and $- C_{j,i} S_j$ are continuous derivations, it suffices to compute for $i,j,k\in I$: 
$$[H_i,S_j](\Psibo_{k,a}) 
= \delta_{j,k} H_i(\Psibo_{i,a} S_{i,aq_i^{-1}}) \Sigma_{j,aq_j^{-2}} - \delta_{i,k} S_j(\Psibo_{k,a})$$
$$=  (-C_{j,i} + \delta_{i,k})  S_j(\Psibo_{k,a}) - \delta_{i,k} S_j(\Psibo_{k,a}) = -C_{j,i}S_j(\Psibo_{k,a}).$$
\end{proof}

\begin{rem} Note that this is a Weyl relation of the Langlands dual Lie algebra ${}^L\mathfrak{g}$. 
\end{rem}

\begin{lem} For any $i,j\in I$ and $a\in q^{\mathbb{Z}}$, we have
$$S_i^2(\Psibo_{j,a}) = 0.$$
\end{lem}

\begin{rem} (i) Note that $S_i^2$, which is not a derivation, is non-zero. For example 
$$S_i^2(\Psibo_{i,a}^{-1}) = - 2 \Psibo_{i,a}^{-1}  S_i(\Psibo_{i,a})S_i(\Psibo_{i,a}^{-1}) = 2 \Psibo_{i,a}^{-3}(S_i(\Psibo_{i,a}))^2\neq 0.$$

(ii) The statement with $i = j$ is equivalent to 
$$S_i(\Sigma_{i,a}) = -  S_{i,aq_i^{-1}} \Sigma_{i,a}\Sigma_{i,aq_i^{-2}},$$
or
$$S_i(\Psibo_{i,a}^{-1}\Sigma_{i,a})= 0.$$
\end{rem}

\begin{proof} If $i\neq j$ it is clear. Suppose that $j = i$. From the relation (\ref{qdiff}), one obtains that for $i\in I$ and $a\in q^{\mathbb{Z}}$, 
$$\Psibo_{i,a}S_i(\Psibo_{i,aq_i^2}) - \Psibo_{i,aq_i^2}S_i(\Psibo_{i,a})$$
is a product of $\Psib_{j,b}$ with $j\neq i$. Hence the image by $S_i$ is zero and we obtain
$$0 = S_i(\Psibo_{i,a})S_i(\Psibo_{i,aq_i^2}) - S_i(\Psibo_{i,aq_i^2})S_i(\Psibo_{i,a}) + \Psibo_{i,a}S_i^2(\Psibo_{i,aq_i^2}) - \Psibo_{i,aq_i^2}S_i^2(\Psibo_{i,a})$$
$$\Psibo_{i,a}S_i^2(\Psibo_{i,aq_i^2}) = \Psibo_{i,aq_i^2}S_i^2(\Psibo_{i,a}).$$
We can apply Lemma \ref{equi}, and so we obtain 
$$\tau_{q_i^2}(S_i^2(\Psibo_{i,a}) \Psibo_{i,a}^{-1}) = S_i^2(\Psibo_{i,a}) \Psibo_{i,a}^{-1}.$$
Now by Lemma \ref{cst}, this implies that $S_i^2(\Psibo_{i,a})$ is equal to a scalar $\Lambda$ multiplied by $\Psibo_{i,a}$. 
But, $\Psibo_{i,a}$ and $S_i^2(\Psibo_{i,a})$ 
are eigenvectors of $H_i$ with difference eigenvalues. Hence $S_i^2(\Psibo_{i,a}) = 0$.
\end{proof}

\begin{prop}\label{kers} For $i\in I$, we have
$$(\on{Im}(\chi_q)\cap \overline{\mathcal{Y}}_{\mathbb{Z}}')\subset
  \on{Ker}(S_i)\text{ and }(\on{Im}(\chi_q)\cap
  \overline{\mathcal{Y}}_{\mathbb{Z}}')\subset \text{Ker}(H_i).$$
\end{prop}

\begin{proof} The first point follows from Lemma \ref{idet} and the
  results in \cite{Fre}.

The second point is clear as 
$$H_i(Y_{j,a}^{\pm 1}) = 0$$
for any $i,j\in I$ and $a\in q^{\mathbb{Z}}$.
\end{proof}

\subsection{$Q$-variables and $QQ$-system}

 The following theorem is one of the main results \cite{FH4} (for convenience, here we use a
 slightly renormalized version of these equations, which appeared in
 \cite{ghl, ghl2}).

Let $W$ be the Weyl group of $\mathfrak{g}$.

\begin{thm}\cite[Theorem 5.1]{FH4} There is a family
  $\underline{Q}_{w(\varpi_i^\vee),q^r}\in
  \widetilde{\mathcal{Y}}_{\mathbb{Z}}'$ parametrized by $(i,r)\in
  I\times \mathbb{Z}$, $w\in W$ satisfying the $QQ$-system and such
  that $\underline{Q}_{\varpi_i^\vee,q^r} = \Psibo_{i,q^r}$ for any
  $(i,r)\in I\times \mathbb{Z}$. More precisely, $(i,r)\in I\times
  \mathbb{Z}$ and $w\in W$ such that $ws_i > w$, we have:
\begin{eqnarray*}
&&{\underline{Q}}_{ws_i(\varpi^\vee_i),\,q^{r}} \underline{Q}_{w(\varpi^\vee_i),\,q^{r-2r_i}} -\ {\underline{Q}}_{ws_i(\varpi^\vee_i),\,q^{r-2r_i}} \underline{Q}_{w(\varpi^\vee_i),\,q^{r}}
\\[4mm]
&=& \prod_{j:\ c_{ij}=-1} \underline{Q}_{w(\varpi^\vee_j),\,q^{r-r_i}} 
\prod_{j:\ c_{ij}=-2} \underline{Q}_{w(\varpi^\vee_j),\,q^{r}}\underline{Q}_{w(\varpi^\vee_j),\,q^{r-2}} 
\\[4mm]
&\times&\prod_{j:\ c_{ij}=-3} \underline{Q}_{w(\varpi^\vee_j),\,q^{r+1}}\underline{Q}_{w(\varpi^\vee_j),\,q^{r-1}}\underline{Q}_{w(\varpi^\vee_j),\,q^{r-3}}.
\end{eqnarray*} 
\end{thm}

In particular, we can now compute $S_i(\Psibo_{j,q^r})$
  explicitly as follows.

\begin{thm} For any $(i,r)\in I \times \mathbb{Z}$, we have
\begin{equation}    \label{SiPsi}
  S_i(\Psibo_{i,q^r}) = \underline{Q}_{s_{i}(\varpi_{i^\vee}),q^r}.
\end{equation}
And $S_i(\Psibo_{i,q^r}) = 0$ for $j \neq i$.
\end{thm}

\begin{proof}
It is proved in \cite{FH4} that 
$$
\underline{Q}_{s_{i}(\varpi_{i^\vee}),q^r} =
\underline{\Psi}_{s_{i}(\varpi_{i^\vee}),q^r}\Sigma_{i,aq_i^{-2}}
$$
for a monomial $\underline{\Psi}_{s_{i}(\varpi_{i^\vee}),q^r}$ which
can be computed as
$$
\underline{\Psi}_{s_{i}(\varpi_{i^\vee}),q^r} = \Psibo_{i,q^r}
S_{i,q^rq_i^{-1}}
$$
(see \cite{ghl, ghl2} for the normalization). Then, the result follows
from the defining formulas of $S_i$.
\end{proof}

\begin{thm}\label{lw} Let $w_0\in W$ be the longest Weyl group element. Then for any $(i,r)\in I\times \mathbb{Z}$ and $j\in I $ we have
$$S_j({\underline{Q}}_{w_0(\varpi^\vee_i),\,q^{r}}) = 0.$$
\end{thm}

\begin{proof} Let $k\in I$ so that $w_0(\varpi^\vee_i) = - \varpi^\vee_k$. 

It follows from \cite{ghl} that ${\underline{Q}}_{w_0(\varpi^\vee_i),\,q^{r}}$ is the $q$-character of a negative prefundamental representation, namely, the representation of the quantum affine Borel algebra of highest $\ell$-weight $\Psibo_{j,q^{r - h^\vee d}}^{-1}$ (see \cite[Section 9.3.2]{ghl} for details). In particular, $\Psibo_{i,q^{r - h^\vee d}}{\underline{Q}}_{w_0(\varpi^\vee_i),\,q^{r}}$ 
is a limit, as a formal power series in $A_{l,c}^{-1}$, of the normalized $q$-characters 
$$\chi_N = \Psibo_{i,q^{r - h^\vee d}}\Psibo_{i,q^{r - h^\vee d - Nr_i}}^{-1}\chi_q(W_{N,q^{r- h^\vee d}}^{(i)}).$$ 
Here $W_{N,q^{r- h^\vee d}}^{(i)}$ is a simple finite-dimensional representation of the quantum affine algebra (a Kirillov--Reshetikhin module). 
The monomial of highest weight in $\chi_q(W_{N,q^{r- h^\vee d}}^{(i)})$ is  $\Psibo_{i,q^{r - h^\vee d}}^{-1}\Psibo_{i,q^{r - h^\vee d - Nr_i}}$, that 
is $\chi_N$ is normalized so that its monomial of highest weight is $1$.
The sequence $\chi_N$ also converges in our topological ring. Now let $j\in I$. As by Proposition \ref{kers} a $q$-character is in the kernel of $S_j$, we have 
$$0 = \Psibo_{i,q^{r - h^\vee d - Nr_j}}^{-1}S_j'(\Psibo_{i,q^{r - h^\vee d}}^{-1}\Psibo_{i,q^{r - h^\vee d - Nr_i}})\chi_N +\Psibo_{i,q^{r - h^\vee d}}^{-1}S_j'(\chi_N).$$
now 
$$S_{i,q^{r - h^\vee d - Nr_i - 1}}\longrightarrow_{N\rightarrow +\infty} 0 $$ 
as
$$\varpi(S_{i,q^{r - h^\vee d - Nr_i - 1}}) = \frac{ r - h^\vee d - N d _i  }{2 r_i}\alpha_i = \frac{ r - h^\vee d   }{2 r_i}\alpha_i - \frac {N  }{2}\alpha_i.$$
We obtain that 
$$\Psibo_{i,q^{r - h^\vee d - Nr_j}}^{-1}S_j'(\Psibo_{i,q^{r - h^\vee d}}^{-1}\Psibo_{i,q^{r - h^\vee d - Nr_j}})\longrightarrow_{N\rightarrow +\infty} 0 $$ 
converges $0$, hence the result.
\end{proof}

In particular, the subalgebra generated by the
${\underline{Q}}_{w_0(\varpi^\vee_i),\,q^{r}}$, for various $i$ and
$r$, is contained in the intersection of kernels of the extended
screening operators $S_j, j \in I$.

\section{Serre relations}\label{sersec}

We now assume that $\mathfrak{g}$ is of simply-laced type and we establish that the $S_i$ satisfy the Serre relations of $\mathfrak{g}$.

\subsection{Type $A_1\times A_1$ relation}

\begin{lem} Let $i,j\in I$ such that $C_{i,j} = 0$. Then $[S_i,S_j] = 0$.\end{lem}

\begin{proof} As above, it suffices to prove the relation on variables $\Psibo_{k,q^r}$.

If $k\neq i, j$, then $S_i(\Psibo_{k,q^r}) = S_j(\Psibo_{k,q^r}) = 0$ and the relation is clear. So we assume $k = i$ or $j$. For example $k = i$. Then no variable $\Psibo_{j,q^s}$ occurs in $S_i(\Psibo_{i,q^r})$ 
and we have $S_j(\Psibo_{i,q^r}) = S_j(S_i(\Psibo_{i,q^r})) = 0$. This implies the relation on $\Psibo_{i,q^r}$.
\end{proof}

\subsection{Type $A_2$ relation}

\begin{prop}
Suppose that $C_{i,j} = C_{j,i} = -1$. Then we have the Serre relations
\begin{equation}\label{sij}[S_i,[S_i,S_j]] = 0 \qquad 
    [S_j,[S_j,S_i]] = 0.\end{equation}
\end{prop}

\begin{proof}
 It is sufficient to prove the first of the two relations
  (the other is
obtained by switching $i$ and $j$). As above, it suffices to prove this
relation applied to the $\Psibo_{k,q^r}$
where $(k,r)\in V$ and $k = i$ or $j$. And we
can reduce the statement to the rank $2$ case of the Lie algebra
$A_2$ using the argument of \cite[Section 4.2]{FH3}.

We will set
with $i = 1$ and $j = 2$ and write the $QQ$-relation corresponding to
the node $2$ and the neutral Weyl group element. We have, for very
$a\in q^{\mathbb{Z}}$, 
$${\underline{Q}}_{\varpi_2^\vee,a} {\underline{Q}}_{\varpi_1^\vee - \varpi_2^\vee,a q^2}  
- {\underline{Q}}_{\varpi_2^\vee,aq^2} {\underline{Q}}_{\varpi_1^\vee - \varpi_2^\vee,a }  = {\underline{Q}}_{\varpi_1^\vee,aq}.$$
As $S_1({\underline{Q}}_{\varpi_2^\vee,a}) = 0$, we obtain
$${\underline{Q}}_{\varpi_2^\vee,a} S_{1}({\underline{Q}}_{\varpi_1^\vee - \varpi_2^\vee,a q^2})  
- {\underline{Q}}_{\varpi_2^\vee,aq^2} S_{1}({\underline{Q}}_{\varpi_1^\vee - \varpi_2^\vee,a })  = {\underline{Q}}_{\varpi_2^\vee - \varpi_1^\vee,aq}.$$
And we have also the $QQ$-relation corresponding to the node $2$ and the Weyl group element $s_1$:
$${\underline{Q}}_{\varpi_2^\vee,a} {\underline{Q}}_{- \varpi_1^\vee,a q^2} 
- {\underline{Q}}_{\varpi_2^\vee,aq^2} {\underline{Q}}_{-\varpi_1^\vee ,a }  = {\underline{Q}}_{\varpi_2^\vee - \varpi_1^\vee,aq}.$$
Hence, we obtain
$${\underline{Q}}_{\varpi_2^\vee,a} ({\underline{Q}}_{- \varpi_1^\vee,a q^2} - S_1({\underline{Q}}_{\varpi_1^\vee - \varpi_2^\vee,aq^2}))  
=  {\underline{Q}}_{\varpi_2^\vee,aq^2} ({\underline{Q}}_{-\varpi_1^\vee ,a } - S_1({\underline{Q}}_{\varpi_1^\vee - \varpi_2^\vee,a}))$$
By Lemma \ref{cst}, this implies that 
$$S_1({\underline{Q}}_{\varpi_1^\vee - \varpi_2^\vee,a}) = {\underline{Q}}_{-\varpi_1^\vee,a } + \lambda {\underline{Q}}_{\varpi_2^\vee,a}.$$ 
 for a constant $\lambda$. But, as the weight of ${\underline{Q}}_{-\varpi_1^\vee,a }$ and ${\underline{Q}}_{\varpi_2^\vee,a}$ are distinct, this implies 
that 
$$S_1({\underline{Q}}_{\varpi_1^\vee - \varpi_2^\vee,a}) = {\underline{Q}}_{-\varpi_1^\vee,a }.$$
In particular, we obtain
$$0 = S_{1}(S_1({\underline{Q}}_{\varpi_1^\vee - \varpi_2^\vee,a})) = [S_{1},[S_{1},S_{2}]](\Psibo_{2,a}).$$
As $S_{2}(S_{2}(\Psibo_{2,a})) = 0$, this also implies
$$0 = S_{2}(S_{1}({\underline{Q}}_{\varpi_1 - \varpi_2,a})) = [S_{2},[S_{2},S_{1}]](\Psibo_{2,a}).$$
and so, exchanging $1$ and $2$, we get 
$$[S_{1},[S_{1},S_{2}]](\Psibo_{1,a}) = 0.$$
\end{proof}

\subsection{Action of the Borel algebra}

We have established the following.

\begin{thm} Let $\mathfrak{b}_- = \h \oplus \n_-$ be the
  Borel subalgebra of $\mathfrak{g}$, generated by elements
  $f_i,
  \alpha_i^\vee,
  i\in I$. Then the assignment $ f_i\mapsto S_i,
  \alpha_i^\vee \mapsto
  H_i$
defines a homomorphism of Lie algebras
$$\mathfrak{b}_-\rightarrow
\mathcal{D}(\overline{\mathcal{Y}}_{\mathbb{Z}}' \underset\Z\otimes \C),$$
where $\mathcal{D}(A)$ denotes the algebra of derivations of $A$.
In particular, $\overline{\mathcal{Y}}_{\mathbb{Z}}'
\underset\Z\otimes \C$ is a representation of the Lie algebra
$\mathfrak{b}_-$.
\end{thm}

\section{Action of $\g$ in the case of $sl_2$}\label{adddisc} 

As explained in the Introduction, we expect that the action of
  the Borel subalgebra $\bb_-$ we have defined above can be extended to
  an action of the whole simple Lie algebra $\g$ on a subalgebra
   of $K^{\C}_0(\OO)$. We will now construct this action
  explicitly in the case $\g=sl_2$.
  
\subsection{Derivations} The Weyl group action of \cite{FH3} can be written on a more elementary ring that in the general case. 

In contrast to the previous section, we do not use topological ring but we focus on the formal ring 
$$\Pi' = \mathbb{Z}[\Psib_{a}^{\pm 1}, \Sigma_a^{\pm 1},[\lambda]]_{a\in\mathbb{C}*,\lambda\in P_{\mathbb{Q}}},$$
with the relation
\begin{equation}\label{qfidd}\Sigma_a = 1 + A_a^{-1}\Sigma_{aq^{-2}}\text{ , $a\in\mathbb{C}^*$,}\end{equation} 
where 
$$A_a = Y_{aq^{-1}}Y_{aq}\text{ and }Y_a = [\omega]\Psib_{aq^{-1}}\Psib_{aq}^{-1}.$$

For $a\in q^{\mathbb{Z}}$, let as above $\Psibo_a = [-(r + 1)\omega/2]\Psib_a$ so that $Y_a = \Psibo_{aq^{-1}}\Psibo_{aq}^{-1}$.

We consider the following ring: 
$$\Pi_\mathbb{Z}' = \mathbb{Z}[ \Psibo_a^{\pm 1}, \Sigma_a^{\pm 1} ]_{a\in q^{\mathbb{Z}}}.$$

\begin{prop} There is a unique derivation 
$$S : \Pi_\mathbb{Z}'\rightarrow \Pi_\mathbb{Z}',$$ 
so that for $a = q^r$ we have 
$$S(\Psibo_{a}) = \Psibo_{aq^{-2}}^{-1} \Sigma_{aq^{-2}}\text{ , }S(\Sigma_a) = \Psibo_a^{-1}
\Psibo_{aq^{-2}}^{-1}\Sigma_{a}\Sigma_{aq^{-2}}.$$
\end{prop}

\begin{proof}
It suffices to check the compatibility with the relation (\ref{qfidd}): 
$$S(1 + A_a^{-1}\Sigma_{aq^{-2}}) = S(A_a^{-1})\Sigma_{aq^{-2}} + A_a^{-1}S(\Sigma_{aq^{-2}})$$
$$= A_a^{-2} ( \Psibo_{aq^{-2}} \Psibo_{aq^2}^{-2}\Psibo_{a}^{-1} \Sigma_{a} 
- \Psibo_{aq^2}^{-1} \Psibo_{aq^{-4}}^{-1} \Sigma_{aq^{-4}} )\Sigma_{aq^{-2}}
+ A_a^{-1}\Psibo_{aq^{-2}}^{-1}\Psibo_{aq^{-4}}^{-1}\Sigma_{aq^{-2}}\Sigma_{aq^{-4}}$$
$$=   A_a^{-2} \Psibo_{aq^{-2}} \Psibo_{aq^2}^{-2} \Psibo_{a}^{-1} \Sigma_{a}\Sigma_{aq^{-2}} = S(\Sigma_a).$$
\end{proof}

As above, we explain the relation with the screening operators of \cite{Fre}. Let us define for $a = q^r$: 
$$S_{a} = -  \Psibo_{aq}^{-1} \Psibo_{aq^{-1}}^{-1}.$$
Then we have for any $a\in q^{\mathbb{Z}}$ we have as in \cite{Fre} 
$$S_{aq} = A_{a} S_{aq^{-1}}.$$
Note also that we can rewrite
$$S(\Psibo_{a}) = - \Psibo_{a} S_{aq^{-1}} \Sigma_{aq^{-2}}\text{ , }S(\Sigma_{a}) = -  S_{aq^{-1}} \Sigma_a \Sigma_{aq^{-2}}.$$
We recover the operators in \cite{Fre} as 
$$S(Y_{a}) = - \Psibo_{aq}^{-1}\Psibo_{aq^{-1}} S_{aq^{-2}} \Sigma_{aq^{-3}}  + \Psibo_{aq^{-1}} \Psibo_{aq}^{-1} S_{a} \Sigma_{aq^{-1}} 
=  Y_a (-S_{aq^{-2}} \Sigma_{aq^{-3}} + S_a \Sigma_{aq^{-1}} ) =  Y_{a} S_{a}.$$
We have also 
$$S^2(\Psibo_{a}) = 0 = S(\Psibo_{a}^{-1}\Sigma_{a}).$$

\begin{prop} There is a unique derivation $S'$ of $\Pi_\mathbb{Z}'$ 
so that for $a = q^r$:
$$S'(\Psibo_{a}) = 0\text{ , }S'(\Sigma_a) = \Psibo_{aq^2}\Psibo_a.$$
\end{prop}

\begin{proof}
As above, it suffices to check the compatibility with the relation (\ref{qfidd}): 
$$S'(1 + A_a^{-1}\Sigma_{aq^{-2}}) =  A_a^{-1}S'(\Sigma_{aq^{-2}}) = A_a^{-1}  \Psibo_{aq^{-2}}\Psibo_a = S'(\Sigma_a).$$
\end{proof}

\begin{rem} (i) $S'(\Sigma_a)$ satisfies the $q$-difference equation 
$$S'(\Sigma_a) = A_{i,a}^{-1}S'(\Sigma_{aq^{-2}}),$$ 
but it does not imply 
that $S'(\Sigma_a)$ is zero.

(ii) Note that we have
$$S'(\Psibo_a^{-1}\Sigma_a) = \Psibo_a^{-1} S'(\Sigma_a) = \Psibo_{aq^2}.$$
\end{rem}

\begin{prop}    \label{sl2triple}
There is a unique derivation $H$ of $\Pi_\mathbb{Z}'$ so that for $a = q^r$: 
$$H(\Psibo_{a}) = \Psibo_a\text{ , }H(\Sigma_a) = 0.$$
Then we have the standard $sl_2$ relations
$$[S',S] = H, \quad [H,S] = - 2S, \quad [H,S'] = 2 S'.$$
\end{prop}

\begin{proof} As $[S',S]$ is a derivation of $\Pi_\mathbb{Z}'$, to prove the existence it suffices to compute
$$[S',S](\Psibo_a) = (S'S)(\Psibo_a) =  \Psibo_{aq^{-2}}^{-1} S'(\Sigma_{aq^{-2}}) = 
 \Psibo_{aq^{-2}}^{-1} \Psibo_{aq^{-2}}\Psibo_a = \Psibo_a,$$
$$[S',S](\Sigma_a) =  \Psibo_a^{-1}\Psibo_{aq^{-2}}^{-1}S'(\Sigma_{a}\Sigma_{aq^{-2}})
-  S(  \Psibo_{aq^2}\Psibo_a)$$
$$=     \Psibo_a^{-1}\Psibo_{aq^{-2}}^{-1}( \Psibo_{aq^2}\Psibo_a \Sigma_{aq^{-2}} + \Psibo_{aq^{-2}}\Psibo_a \Sigma_{a})
-  (\Psibo_{aq^{-2}}^{-1} \Sigma_{aq^{-2}}\Psibo_{aq^2} +  \Psibo_{a}^{-1} \Sigma_{a} \Psibo_a)
= 0. $$
The uniqueness is clear. Now, by construction, we have $[S',S] =
H$. Then we check that
$$[H,S](\Psibo_a) = H(\Psibo_{aq^{-2}}^{-1}) \Sigma_{aq^{-2}} - S(\Psibo_a) = - 2 S(\Psibo_a),$$
$$[H,S](\Psibo_a^{-1}\Sigma_a) = - S(-\Psibo_a^{-1}\Sigma_a) = 0 = - 2S(\Psibo_a^{-1}\Sigma_a),$$
$$[H,S'](\Psibo_a) = - S'(\Psibo_a) = 0 = 2S'(\Psibo_a),$$
$$[H,S'](\Psibo_a^{-1}\Sigma_a) = H(\Psibo_{aq^2})  + S'(\Psibo_a^{-1}\Sigma_a) = 2 S'(\Psibo_a^{-1}\Sigma_a).$$
\end{proof}

\begin{rem}
 We have the ring automorphism of $\Pi_\mathbb{Z}'$ of order $4$ defined by 
$$\overline{\Theta}(\Psibo_a) = \Psibo_{aq^{-2}}^{-1}\Sigma_{aq^{-2}}\text{ , }\overline{\Theta}(\Sigma_a) = 1 - \Sigma_a = - A_{a}^{-1}\Sigma_{aq^{-2}}.$$
We have
$$\overline{\Theta}^{-1}S\overline{\Theta} = - S'\text{ and }\overline{\Theta}^{-1}H\overline{\Theta} = -H.$$
It suffices to prove the first relation: $\Psibo_a$ are in the kernel of both derivations and 
$$ \overline{\Theta}^{-1}S\overline{\Theta} (\Psibo_{aq^{-2}}^{-1}\Sigma_{aq^{-2}}) = -  (\Theta^{-1} S)( \Psibo_{a})
= - \Theta^{-1}( \Psibo_{aq^{-2}}^{-1} \Sigma_{aq^{-2}}) = - \Psibo_a. $$

\end{rem}

\subsection{Representation}

Proposition \ref{sl2triple} means that we obtain the structure of an
$sl_2$-module on the complexification of $\Pi_\mathbb{Z}'$. It is a
module with an integral weight because Laurent monomials in the
$\Psib_a$ and the $\Sigma_a$ form a basis of weight vectors with
integral weights.

This action is not locally finite as 
$S'(\Sigma_a^{-1}) = - \Sigma_a^{-2} \Psibo_{aq^2}\Psib_a$ and
$$(S')^N(\Sigma_a^{-1}) = - N! \Sigma_a^{-N - 1} (\Psibo_{aq^2}\Psibo_a)^N\neq 0\text{ for any $N\geq 1$}.$$

\begin{prop} The complexification of the subring
$$\Pi^f = \mathbb{Z}[ \Psibo_a, \Psibo_a^{-1}\Sigma_a ]_{a\in q^{\mathbb{Z}}},$$
is an $sl_2$-submodule which is locally finite.
\end{prop}

\begin{proof} For any $a$, we have 
$$0 = S^2(\Psibo_a) = S(\Psibo_a^{-1}\Sigma_a) = S'(\Psibo_a) = (S')^2(\Psibo_a^{-1}\Sigma_a).$$
This implies that for any monomial $m$ in the $\Psibo_a$, $\Psibo_a^{-1}\Sigma_a$,  we have $S^N(m) = (S')^N(m) = 0$ for $N$ large enough.
\end{proof}

Any monomial in the $\Psibo_a$ is a highest weight vector that
generates a simple finite-dimensional $sl_2$-module in
$\Pi^f$.

\subsection{Categorification and shifted quantum affine algebras}

In conclusion, we discuss the relations with the category
$\mathcal{O}^{sh}$ of representations of shifted quantum affine
algebras (see \cite{Hsh}). Note that the $q$-characters of simple
objects in $\mathcal{O}^{sh}$ are closely related to those of simple
objects in $\mathcal{O}$, see \cite{HN}.

Consider the category $\mathcal{O}_\mathbb{Z}^{sh}$ of finite length
representations in $\mathcal{O}^{sh}$ whose simple constituents
$L(\Psib)$ have highest $\ell$-weight $\Psib$ in $\mathbb{Z}[
  \Psibo_a]_{a\in q^{\mathbb{Z}}}$. Then by \cite[Section 9.4]{ghl},
 $\mathcal{O}_\mathbb{Z}^{sh}$ is a monoidal category whose simple 
constituent are isomorphic to a tensor product of positive
prefundamental representations (with the highest monomial
$\Psibo_{a}$), negative prefundamental representations (with the
  highest monomial $\Psibo_{a}^{-1}$), invertible 
representations and Kirillov--Reshetikhin modules (with the highest monomial $\Psibo_{a}^{-1}\Psibo_{aq^{-2N}}$, $N\geq 0$) . This is very specific to the $sl_2$-case. Let $K_0(\mathcal{O}_\mathbb{Z}^{sh})$ be the Grothendieck ring of $\mathcal{O}_\mathbb{Z}^{sh}$.

\begin{prop} We have a ring isomorphism 
$$K_0(\mathcal{O}_\mathbb{Z}^{sh})\simeq \Pi^f.$$
\end{prop}

\begin{proof} We identify an element in $K_0(\mathcal{O}_\mathbb{Z}^{sh})$ with its image via the $q$-character morphism. Then we have a well-defined ring morphism
$$\phi : \Pi^f\rightarrow K_0(\mathcal{O}_\mathbb{Z}^{sh})$$
defined by 
$$\phi( \Psibo_{a}) = [L(\Psibo_{a})]\text{ , }\phi(\Psibo_a^{-1}\Sigma_a) = [L(\Psibo_a^{-1}\Sigma_a)]$$
as it is compatible with the relation (\ref{qfidd}). 

Then $\phi$ is surjective as its image contains the $q$-character of all simple modules in the category $\mathcal{O}^{sh}$ (see \cite{Hsh}): it is obvious by definition for prefundamental representations, and then it is true for 
the $q$-character of finite-dimensional fundamental representation
$$\Psibo_{aq^{-2}}\Psibo_a^{-1} \Sigma_a - \Psibo_{aq^2} \Psibo_{aq^{-4}}^{-1}\Sigma_{aq^{-4}} = Y_a + Y_{aq^2}^{-1}$$
and more generally of Kirillov--Reshetikhin modules
$$\Psibo_{aq^{-2N}}\Psibo_a^{-1} \Sigma_a - \Psibo_{aq^2} \Psibo_{aq^{-2N - 2}}^{-1}\Sigma_{aq^{-2N-2}}.$$
Then any product of such $q$-characters is in the image.

To conclude, $\phi$ is injective as a basis of $\Pi^f$ (precisely, the
monomials appearing in in $\Psibo_a$, $\Psibo_a^{-1}\Sigma_a$ so that
both factors do not occur for the same $a$) is sent to a family which
is linearly independent in $K_0(\mathcal{O}_\mathbb{Z}^{sh})$.
\end{proof}

\begin{rem} (i) We obtain the structure of an
  $sl_2$-module on 
  the complexification of $K_0(\mathcal{O}_\mathbb{Z}^{sh})$ under which
  the simple classes are weight vectors.

(ii) The complexification of the Grothendieck ring of the subcategory
  of finite-dimensional representations of the ordinary quantum affine
  algebra $U_q(\wh{sl}_2)$ can be identified with the subalgebra of
  $sl_2$-invariants in the complexification of
  $K_0(\mathcal{O}_\mathbb{Z}^{sh})$. Indeed for any $a\in
  q^{\mathbb{Z}}$, we have
$$S(Y_{aq^{-1}}+ Y_{aq }^{-1}) = S'(Y_{aq^{-1}} + Y_{aq}^{-1}) = 0.$$
\end{rem}

\end{document}